\documentclass[10pt]{amsart}
\usepackage[utf8]{inputenc}

\usepackage{amsmath,amstext,amssymb,mathrsfs,amscd,amsthm,indentfirst, bbm}
\usepackage{amsfonts}
\usepackage{stmaryrd}

\usepackage{todonotes}

\usepackage[style=ieee-alphabetic, url=false, backref=false, doi=false, isbn=false, eprint=false]{biblatex}
\DeclareFieldFormat{url}{\textsc{url}\addcolon\space\url{#1}}
\AtBeginBibliography{\setlength{\itemsep}{0pt plus 0.3ex}}

\usepackage{float}
\usepackage{adjustbox}
\usepackage{booktabs}
\usepackage{verbatim}
\usepackage{enumerate}
\usepackage{graphicx}
\usepackage{textcomp}
\usepackage{tikz,tikz-cd}
\usetikzlibrary{patterns}
\usepackage{ifthen}
\usepackage{url}

\usepackage{xcolor}
\definecolor{lightgreen}{RGB}{45,137,105}
\definecolor{purple}{RGB}{155,26,103}
\PassOptionsToPackage{hyphens}{url}
\usepackage{hyperref}
\hypersetup{
    colorlinks  = true,
    linkcolor   = purple,
    citecolor   = lightgreen,
    urlcolor    = [rgb]{0,.40,.80}
}
\usepackage[nameinlink,capitalize]{cleveref}
\usepackage{mathtools}
\usepackage{mleftright}
\usepackage{enumitem}

\usepackage{baskervald}
\usepackage[hmargin=3.3cm,vmargin=3.5cm]{geometry}
\makeatletter
\renewcommand\th@plain{\slshape} 
\makeatother
\usepackage{microtype}

\newcommand{\bC}{\mathbb C}
\newcommand{\bD}{\mathbb D}

\newcommand{\bP}{\mathbb P}
\newcommand{\bQ}{\mathbb Q}

\newcommand{\bZ}{\mathbb Z}

\newcommand{\cB}{\mathcal B}
\newcommand{\cC}{\mathcal C}

\newcommand{\cG}{\mathcal G}
\newcommand{\cH}{\mathcal H}
\newcommand{\cI}{\mathcal I}

\newcommand{\cM}{\mathcal M}

\newcommand{\cO}{\mathcal O}

\newcommand{\cU}{\mathcal U}
\newcommand{\cY}{\mathcal Y}

\newcommand{\fS}{\mathfrak S}

\newcommand{\lra}{\longrightarrow}
\newcommand{\lthra}{\relbar\joinrel\twoheadrightarrow}

\newcommand{\HBM}{H^\mathrm{BM}}

\newcommand{\Hom}{\mathrm{Hom}}

\newcommand{\Grass}{\mathrm{Gr}}

\newcommand{\Hur}{\mathrm{Hur}}

\DeclareMathOperator{\Spec}{Spec}

\DeclareMathOperator{\rank}{rk}

\DeclareMathOperator{\coker}{coker}

\newcommand{\pr}{\mathrm{pr}}
\newcommand{\Yb}{\mathcal{Y}_\mathrm{b}}
\newcommand{\Yt}{\mathcal{Y}_\mathrm{t}}
\newcommand{\Yd}{\mathcal{Y}_\mathrm{d}}
\newcommand{\rb}{\mathrm{b}}
\newcommand{\rd}{\mathrm{d}}
\newcommand{\rt}{\mathrm{t}}

\newcommand{\stacks}[1]{\cite[\href{https://stacks.math.columbia.edu/tag/#1}{Tag #1}]{stacks-project}}

\NewDocumentCommand{\set}{somm}{%
   \IfNoValueTF{#2}
    {\IfBooleanTF{#1}{\{#3 \mid #4\}}{\mleft\{ #3 \mathrel{}\middle\vert\mathrel{} #4 \mright\}}}
    {\mathopen{#2\{}#3 \mathrel{}#2\vert\mathrel{} #4\mathclose{#2\}}}%
  }

\newtheorem{theorem}{Theorem}[section]
\newtheorem*{theorem*}{Theorem}
\newtheorem{theorem-in-progress}[theorem]{Theorem-in-progress}

\newtheorem*{conjecture*}{Conjecture}

\newtheorem{lemma}[theorem]{Lemma}

\newtheorem{proposition}[theorem]{Proposition}

\newtheorem*{restatedproposition}{Proposition \restatednumber}
\newenvironment{repeatproposition}[1]
  {\def\restatednumber{\ref{#1}}\begin{restatedproposition}}
  {\end{restatedproposition}}

\title{The Mumford conjecture via pencils}
\author{Alexis Aumonier}
\date{}
\address{Department of Mathematics, Stockholms universitet, 106 91 Stockholm, Sweden}
\email{alexis.aumonier@math.su.se}

\begin{document}

\begin{abstract}
We present a novel proof of the Mumford conjecture by induction on the cohomological degree, using branched covers and Hurwitz spaces. In addition to classical methods, the proof relies on Harer stability and Pikaart's purity theorem.
\end{abstract}

\maketitle

\bigskip

\noindent For $g \geq 2$, let $\cM_g$ be the moduli stack of smooth connected complex projective curves of genus $g$, and let $\pi \colon \cC_g \to \cM_g$ be the universal curve. Write $\omega_\pi$ for the vertical cotangent bundle of $\pi$, and let $K = c_1(\omega_\pi) \in H^2(\cC_g)$ be its first Chern class. The tautological Miller--Morita--Mumford classes are
\[
    \kappa_i = \pi_!(K^{i+1}) \in H^{2i}(\cM_g), \quad i \geq 1,
\]
where $\pi_!$ is the integration along the fibres of $\pi$. We use (co)homology with rational coefficients throughout the article, and take the (co)homology of complex algebraic stacks in the analytic topology.
\begin{theorem*}[Mumford's conjecture]\hypertarget{mumford}{}
Let $k \geq 0$ and $g \geq 2$ be integers. If $2g \geq 3k+2$, the graded algebra morphism
\[
    \bQ[\kappa_1,\kappa_2,\dots] \lra H^*(\cM_g)
\]
is an isomorphism in degrees $* \leq k$.
\end{theorem*}
Let $\Gamma_{g,b}$ denote the mapping class group of a surface of genus $g$ with $b$ boundary components. There are natural maps $\Gamma_{g,b} \to \Gamma_{g+1,b}$ (gluing a $2$-holed torus) and $\Gamma_{g,b} \to \Gamma_{g,0} = \Gamma_g$ (gluing discs), and Harer's stability theorem \cite{harer,ivanov,ivanov-closed,randal-williams} says that these induce isomorphisms in integral homology in the range\footnote{The range can be slightly improved, see \cite{galatius-kupers-randal-williams}, but we have chosen to pick a uniform bound to simplify the exposition. We use the range found in the very accessible \cite[Theorems~1.1 \& 1.2]{wahl}. However, the strategy employed in this article does not depend on any specific range, and stability with any slope and offset would be sufficient.} of degrees $* \leq \frac{2}{3}g - \frac{2}{3}$. Rationally, Mumford conjectured \cite[p.~272]{mumford} that the stable cohomology ring of $\cM_g \simeq B\Gamma_g$ should be the polynomial ring in the kappa classes $\kappa_i$. As Miller \cite{miller} and Morita \cite{morita} have shown that the classes $\kappa_i$ are algebraically independent in the stable range, Mumford's conjecture amounts to asking whether these classes generate the full stable cohomology. This is what we show in this work.

The Mumford conjecture was proved by Madsen and Weiss, by methods of homotopy theory, in their landmark paper \cite{madsen-weiss}. Starting from the work of Tillmann \cite{tillmann}, they show the stronger result that the group completion of the $E_2$-algebra $\sqcup_g B\Gamma_{g,1}$ is the infinite loop space of a certain Thom spectrum $\mathrm{MTSO}(2)$. The Mumford conjecture then follows by an easy rational computation. Multiple alternative proofs have since appeared \cite{galatius-madsen-tillmann-weiss,galatius-randal-williams,eliashberg-galatius-mishachev}, also proving this stronger homotopical version of the conjecture. Recently, Bianchi \cite{bianchi} gave a different proof by identifying the two-fold delooping of $\sqcup_g B\Gamma_{g,1}$ and showing that it has the rational homotopy type of a product of even Eilenberg--MacLane spaces. Das and Petersen gave a streamlined rendition of Bianchi's proof in \cite{das-petersen}. This new proof uses the connection between the moduli of curves and Hurwitz spaces, which parameterise branched covers of the disc.

The present article also exploits this classical connection. However, we do not identify a delooping of $\sqcup_g B\Gamma_{g,1}$, and we rely on Harer stability in an essential way.

\subsection*{Outline} We present a short outline of the overall argument. We consider the Grassmann bundle of pluricanonical pencils $p \colon \cG \to \cM_g$, and its open locus $\cU \subset \cG$ parameterising simply branched covers of $\bP^1$. Relating $\cU$ and a Hurwitz space $\Hur^T_{\fS_e}$, together with Harer stability and the fact that the stable homology of $\Hur^T_{\fS_e}$ vanishes in degrees $* \geq 2$, we show that the restricted projection $p|_\cU$ is the zero morphism in homology in a range. By Hodge theory and Pikaart's purity theorem \cite{pikaart}, this implies that for any $\alpha \in H^j(\cM_g)$, $j \geq 2$, $g \gg 0$, $p^*(\alpha)$ is equal to a sum of classes pushed forward from the $(j-2)$\textsuperscript{nd} cohomology of the discriminant locus $\cG \setminus \cU$. We give a geometric description of this locus using iterated Grassmann bundles over the universal curve. By explicit Chern class computations, and using a computation of Looijenga \cite{looijenga}, we show by induction that these latter classes must be pushed forward to tautological classes. Finally, to return to $\alpha$ from $p^*(\alpha)$, we use the Grothendieck--Riemann--Roch formula.

In the last section of this paper, we also give a short proof of the algebraic independence of the tautological classes in the stable range, essentially simplifying Morita's argument \cite{morita}.

\subsection*{AI Declaration} ChatGPT-6.2 Astra was used to help develop the proof presented in this article. At the outset, the human suggested strategies using pluricanonically embedded curves, but the model ultimately proposed and worked out the strategy using pencils and Hurwitz spaces. This final manuscript was fully written by the human. He thanks OpenAI for providing access to its models through its programme for academic researchers.

\subsection*{Acknowledgements} I am grateful to Andrea Bianchi and Dan Petersen for useful comments on an earlier version. I was supported by Dan Petersen's Wallenberg Scholar fellowship.

\section{Pluricanonical pencils}

Fix some\footnote{We need $m \geq 4$ for the vanishing of cohomology groups in \cref{subsection:incidence}. For $g \geq 5$, $m \geq 2$ suffices.} integer $m \geq 4$. For $g \geq 2$, we define $E = \pi_*(\omega_\pi^{\otimes m})$ and set $e = m(2g-2)$. By cohomology and base change, since $e > 2g-2$, the sheaf $E$ is locally free of rank $(2m-1)(g-1)$. Let
\[
    p \colon \cG = \Grass_{\cM_g}(2,E) \lra \cM_g
\]
be the Grassmann bundle of two-dimensional subspaces. For a curve $[C] \in \cM_g$, we regard an element in the fibre $p^{-1}([C])$ as a pencil on $C$. Recall in particular that a basepoint-free pencil $V \subset H^0(C, \omega_C^{\otimes m})$ defines by evaluation a branched cover $C \to \bP(V^\vee) \cong \bP^1$ of degree $e$. Let $\cU \subset \cG$ be the open locus of the basepoint-free pencils that define simply branched covers, i.e. for which every branch point has a unique ramification point over it, of ramification index $2$. In essence, our key cohomological observation is the following:
\begin{proposition}\label[proposition]{open-restriction-vanishing}
Let $j \geq 2$ and assume that $3j \leq 2g-2$. Then the induced morphism
\[
    (p|_\cU)^* \colon H^j(\cM_g) \lra H^j(\cU)
\]
is zero.
\end{proposition}
We shall prove \cref{open-restriction-vanishing} later in \cref{section:hurwitz} by studying the restricted map $p|_\cU$ in cohomology using Hurwitz spaces. However, to streamline the exposition, we first explain how this vanishing, together with a study of the complement locus $\cG \setminus \cU$, implies the Mumford conjecture.

\section{The discriminant locus}

\subsection{Incidence conditions}\label{subsection:incidence}

An element in the complement $\cG \setminus \cU$ is a pencil that either has a basepoint or defines a branched cover of $\bP^1$ with a ramification point of index $\geq 3$ or two distinct ramification points over the same branch point. We shall define three incidence stacks corresponding to these cases\footnote{In the notation for these stacks, b stands for \textbf{b}asepoint, t for \textbf{t}riple ramification multiplicity, and d for two \textbf{d}istinct ramification points.}, which record either the basepoint or the marked ramification point and a line of sections in the linear system vanishing to high order. These stacks were first considered by Mochizuki \cite[\S6.4, p.~413]{mochizuki}.

Let $\Delta \subset \cC_g \times_{\cM_g} \cC_g$ be the diagonal divisor and write $\mathrm{pr}_i \colon \cC_g \times_{\cM_g} \cC_g \to \cC_g$ for the two projections, $i = 1,2$. By cohomology and base change, the sheaf 
\[
    J_\Delta = (\pr_2)_*((\pr_1^*\omega_\pi^{\otimes m})|_\Delta)
\]
is locally free, with fibre above $(C,x)$ given by $H^0(C, \omega_C^{\otimes m}|_x)$. By Serre duality we also have 
\[
    H^1(C,\omega_C^{\otimes m}(-x)) \cong H^0(C, \omega_C^{\otimes 1-m}(x))^\vee = 0
\]
because $\deg \omega_C^{\otimes 1-m}(x) = (1-m)(2g-2) + 1 < 0$. It follows that the evaluation map $ \pi^*E \to J_\Delta$ is surjective. We write $E(-\Delta)$ for its kernel. Our first incidence stack is defined by the Grassmann bundle
\begin{equation}\label{eqn:Yb}
    \Yb = \Grass_{\cC_g}(2, E(-\Delta)) \lra \cC_g.
\end{equation}
The Serre duality computation above also holds for the divisor $3\Delta$, and we let 
\begin{equation}\label{eqn:J3D-E3D}
    J_{3\Delta} = (\pr_2)_*((\pr_1^*\omega_\pi^{\otimes m})|_{3\Delta}), \quad E(-3\Delta) = \ker( \pi^*E \to J_{3\Delta}).
\end{equation}
In other words, $J_{3\Delta}$ is the relative (to $\pi$) second jet bundle of $\omega_\pi^{\otimes m}$. We let $\pi^*E/\ell$ denote the tautological quotient bundle on $\bP_{\cC_g}(\pi^*E)$, and use the same notation for its restriction to $\bP_{\cC_g}(E(-3\Delta)) \subset \bP_{\cC_g}(\pi^*E)$. Our second incidence stack is the iterated projective bundle
\begin{equation}\label{eqn:Yt}
    \Yt = \bP_{\bP_{\cC_g}(E(-3\Delta))}(\pi^* E / \ell) \lra \bP_{\cC_g}(E(-3\Delta)) \lra \cC_g.
\end{equation}

Let $\cC_g^2$ be the two-fold fibre product of the universal curve over $\cM_g$. The second projection $\cC_g \times_{\cM_g} \cC_g^2 \to \cC_g^2$ admits two sections doubling either the first or the second marked point. We write $\Delta_x, \Delta_y \subset \cC_g \times_{\cM_g} \cC_g^2$ for their respective images. We let
\begin{equation}\label{eqn:J2Dx2Dy-E2Dx2Dy}
    J_{2\Delta_x + 2\Delta_y} = (\pr_2)_*((\pr_1^*\omega_\pi^{\otimes m})|_{2\Delta_x + 2\Delta_y}), \quad E(-2\Delta_x - 2\Delta_y) = \ker( \pi_2^*E \to J_{2\Delta_x + 2\Delta_y})
\end{equation}
where $\pr_i$ are the two projections onto the factors of $\cC_g \times_{\cM_g} \cC_g^2$, and $\pi_2 \colon \cC_g^2 \to \cM_g$ is the projection. As above, by cohomology and base change and Serre duality, the sheaves $J_{2\Delta_x + 2\Delta_y}$ and $E(-2\Delta_x - 2\Delta_y)$ are locally free. We likewise write $\pi_2^*E / \ell$ for the quotient bundle on $\bP_{\cC_g^2}(\pi_2^*E)$ and its restriction to $\bP_{\cC_g^2}(E(-2\Delta_x - 2\Delta_y))$. Our third incidence stack is the iterated bundle
\begin{equation}\label{eqn:Yd}
    \Yd = \bP_{\bP_{\cC_g^2}(E(-2\Delta_x - 2\Delta_y))}(\pi_2^*E/\ell) \lra \bP_{\cC_g^2}(E(-2\Delta_x - 2\Delta_y)) \lra \cC_g^2.
\end{equation}
Forgetting the incidence data (marked points and lines) yields maps $f_\nu \colon \cY_\nu \to \cG$ for $\nu \in \{\rb, \rt, \rd\}$.
\begin{lemma}\label[lemma]{proper-maps}
For $\nu \in \{\rb, \rt, \rd\}$, the stacks $\cY_\nu$ are smooth of dimension $\dim \cG -1$. The maps $f_\nu$ are proper and their images cover $\cG \setminus \cU$.
\end{lemma}
\begin{proof}
The universal curve $\cC_g$ and its two-fold product $\cC_g^2$ are smooth. As the $\cY_\nu$ are constructed as iterated Grassmann bundles of locally free sheaves, they are also smooth. Their dimensions are also directly computed to be equal to $\dim \cG - 1$ from their descriptions as iterated bundles. 
Furthermore, each $\cY_\nu$ is proper over $\cM_g$ and $\cG \to \cM_g$ is projective hence separated. It follows from \stacks{01W6} (up to base change to a scheme atlas of $\cM_g$) that each $f_\nu$ is proper.

That the images of the maps $f_\nu$ cover $\cG \setminus \cU$ follows from our definitions and the analysis at the beginning of this section. Indeed, a point of $\cG \setminus \cU$ corresponds to a pencil that either has a basepoint or defines a branched cover that is not simply branched. In the first case, the data of a basepoint of the linear system yields a lift to $\Yb$. If the branched cover is not simple, it will either have a point of ramification index $\geq 3$, thus giving an element of $\Yt$, or have two distinct ramification points over the same branch point and thus be in the image of $f_\rd$.
\end{proof}

\subsection{Hodge theory}
Write $f_{\nu!}$ for the cohomological pushforward defined as the Poincaré dual of the proper pushforward in Borel--Moore homology. Its existence follows from the smoothness of $\cY_\nu$ and the properness of $f_\nu$ established in \cref{proper-maps}.

\begin{proposition}\label[proposition]{pushforward-formula}
Let $k \geq 2$ and $g \geq 2k+1$. For every $2 \leq j \leq k$ and every $x \in H^j(\cM_g)$, there exist classes $\beta_\nu \in H^{j-2}(\cY_\nu)$ such that
\begin{equation}\label{eqn:pullback-is-sum}
    p^*(x) = \sum_{\nu \in \{\rb, \rt, \rd\}} f_{\nu!}(\beta_\nu).
\end{equation}
\end{proposition}
\begin{proof}
The long exact sequence of the pair $(\cG, \cG \setminus \cU)$ in Borel--Moore homology
\[
    \dots \lra \HBM_*(\cG \setminus \cU) \lra \HBM_*(\cG) \lra \HBM_*(\cU) \lra \dots
\]
is an exact sequence of mixed Hodge structures. Let $W_\bullet$ be Deligne's weight filtration. Restricting to the piece of weight $j-2\dim \cG$ and using Poincaré duality for the smooth stacks $\cU$ and $\cG$, we obtain an exact sequence
\[
    W_{j-2\dim\cG}\HBM_{2\dim\cG-j}(\cG \setminus \cU)(-\dim \cG) \lra W_jH^j(\cG) \lra W_jH^j(\cU).
\]
Now, by \cite[Proposition~(8.2.5)]{deligne}\footnote{\cite{deligne} is written for schemes and not stacks. However, we may rigidify the situation by passing to a finite level cover, see e.g. \cite[\S~5.4, p.~108]{deligne-mumford}, and take invariants under the action of the group of deck transformations on the rational cohomology to obtain the corresponding results for our stacks.}, one has a surjection
\[
    \sum_\nu  f_{\nu*} \colon \bigoplus_{\nu \in \{\rb, \rt, \rd\}} W_{j-2\dim\cG}\HBM_{2\dim\cG-j}(\cY_\nu)  \lthra W_{j-2\dim\cG}\HBM_{2\dim\cG-j}(\cG \setminus \cU).
\]
Applying Poincaré duality to the smooth stacks $\cY_\nu$, we obtain the following exact sequence
\[
    \bigoplus_{\nu \in \{\rb, \rt, \rd\}} W_{j-2}H^{j-2}(\cY_\nu)(-1) \overset{\sum_\nu f_{\nu!}}{\lra} W_jH^j(\cG) \lra W_jH^j(\cU).
\]
By \cref{open-restriction-vanishing}, any class $x \in H^j(\cM_g)$ vanishes when pulled back to $\cU$. The exact sequence above then shows that for any $x \in W_jH^j(\cM_g)$, $p^*(x)$ is in the image of $\sum_\nu f_{\nu!}$. For $g \geq 2k+1$, Pikaart's purity theorem \cite[Corollary~4.6]{pikaart}\footnote{We wish to point out a little mistake in Pikaart's article. Let $S \subset \overline{\cM}_{g+1}$ be the locus of irreducible stable curves with exactly one node, and let $U_S \subset \overline{\cM}_{g+1}$ be a small $\cC^\infty$ tubular neighbourhood of $S$. The stratum $S$ is isomorphic to $\cM_{g,2} / \fS_2$ by normalising the nodal curve. Let $\pi \colon U_S \to S$ be a retraction and $p \colon S \cong \cM_{g,2} / \fS_2\to \cM_g$ be the map that forgets the marked points. On page 478 of \cite{pikaart}, before Remark 4.1, it is asserted that the map $p \circ \pi \colon U_S \setminus S \to \cM_g$ induces an isomorphism in homology in a range of degrees $* \ll g$. One can however show that this is not true in cohomological degree $4$. Indeed, $U_S \setminus S$ is a circle bundle over $\cM_{g,2} / \fS_2$, so by ordering the two marked points we obtain a double cover $\widetilde{U_S \setminus S} \to U_S \setminus S$, whose total space is a circle bundle over $\cM_{g,2}$. Smoothing the node shows that this is the circle bundle of the vector bundle $T_x \otimes T_y$ where $T_x,T_y$ are the tangent spaces at the two marked points $x,y$. Hence its Euler class is given by the sum of psi classes $-\psi_1-\psi_2$. By Looijenga's computation \cite[Proposition~2.2]{looijenga}, the stable cohomology of $\cM_{g,2}$ is the polynomial ring in the classes $\psi_1,\psi_2$ over the stable cohomology of $\cM_g$. It follows from the Gysin sequence of the circle bundle that $(\psi_1-\psi_2)^2$ is non-zero in $H^4(\widetilde{U_S \setminus S})$ and is not pulled back from $\cM_g$. This class is also invariant under the permutation action, so it descends to a class in $H^4(U_S \setminus S)$ which is not pulled back from $H^4(\cM_g)$. To recover \cite[Corollary~4.6]{pikaart}, we may use his Corollary~4.5 and the first sentence of his proof of Corollary~4.6 combined with Harer stability and the fact that the stabilisation maps are morphisms of mixed Hodge structures.} shows that $W_jH^j(\cM_g) = H^j(\cM_g)$. Thus the formula~\eqref{eqn:pullback-is-sum} holds for any class $x \in H^j(\cM_g)$.
\end{proof}

\section{The tautological ring}

Write $RH^*(\cM_g) \subset H^*(\cM_g)$ for the subalgebra generated by the tautological classes $\kappa_i$.

\begin{proposition}\label[proposition]{generation}
For $k \geq 0$ and $g \geq 2k+1$, one has $H^j(\cM_g) = RH^j(\cM_g)$ for $0 \leq j \leq k$.
\end{proposition}
\begin{proof}
We shall prove the result by induction on $j$, and we first outline the argument. As $p \colon \cG \to \cM_g$ is a Grassmann bundle built from $\omega_\pi$, it will suffice to show that for any $x \in H^j(\cM_g)$ the class $p^*(x)$ is expressible in terms of $p^*\kappa_i$ and the characteristic classes of the tautological bundle on $\cG$. For large enough genus $g$, \cref{pushforward-formula} shows that $p^*(x)$ is equal to a sum of classes $\beta_\nu$ pushed forward from the $\cY_\nu$ from the \emph{lower degree} $j-2$. The incidence stacks $\cY_\nu$ were explicitly constructed as iterated Grassmann bundles on the universal curve $\cC_g$ or its two-fold product $\cC_g^2$. Looijenga \cite{looijenga} has shown, independently of the Mumford conjecture, that the stable cohomology of $\cC_g^s$ is generated as a module over the stable cohomology of $\cM_g$ by some explicit geometric classes. By induction, this shows that the classes $\beta_\nu$ can be expressed in terms of the $\kappa_i$ and these other geometric classes. By explicit computations, we show that the latter classes are pushed forward to classes expressed as polynomials in the $\kappa_i$ and the Chern classes of the tautological bundle on $\cG$. We finally conclude by the Grothendieck--Riemann--Roch theorem.

\bigskip

The stack $\cM_g$ is connected so $H^0(\cM_g) = RH^0(\cM_g) = \bQ$, and $H^1(\cM_g) = RH^1(\cM_g) = 0$ by Powell's perfectness theorem \cite{powell}. Suppose that the proposition has been proved in all degrees $< j$, with $2 \leq j \leq k$, and let $\alpha \in H^j(\cM_g)$. Choose classes $\beta_\nu \in H^{j-2}(\cY_\nu)$ as in \cref{pushforward-formula} for $p^*(\alpha)$. Recall from~\eqref{eqn:Yb}, \eqref{eqn:Yt}, and \eqref{eqn:Yd} that
\begin{align*}
    \Yb &= \Grass_{\cC_g}(2, E(-\Delta)), \\
    \Yt &= \bP_{\bP_{\cC_g}(E(-3\Delta))}(\pi^* E / \ell), \\
    \Yd &= \bP_{\bP_{\cC_g^2}(E(-2\Delta_x - 2\Delta_y))}(\pi_2^*E/\ell).
\end{align*}
Let $S$ be the tautological $2$-plane bundle on $\cG$, and use the same notation for its pullback to any $\cY_\nu$. For example, $S$ is the tautological $2$-plane bundle on $\Yb$. On the iterated Grassmann bundles $\Yt$ and $\Yd$ we also have the line subbundle $\ell \subset S$, obtained by pulling back the tautological line bundle of $\bP_\cG(S)$ along the maps that forget the marked points. By the Grassmann formula for cohomology, $H^*(\Yb)$ is generated as an algebra over $H^*(\cC_g)$ by the classes $c_1(S)$ and $c_2(S)$. Likewise, $H^*(\Yt)$ is generated as an algebra over $H^*(\cC_g)$ by $c_1(\ell)$ and $c_1(S/\ell)$. As $c_1(S/\ell) = c_1(S) - c_1(\ell)$, we might also pick $c_1(\ell)$ and $c_1(S)$ as generators. In the same fashion, $H^*(\Yd)$ is generated as an algebra over $H^*(\cC_g^2)$ by $c_1(\ell)$ and $c_1(S)$.

Let us now recall Looijenga's theorem. Recall that $K = c_1(\omega_\pi)$. Let $r_x,r_y \colon \cC_g^2 \to \cC_g$ be the projections retaining the first and second markings respectively. Set $K_x = r_x^*K$, $K_y = r_y^* K$, and let $\Delta \in H^2(\cC_g^2)$ be the class of the diagonal. By \cite[Theorem~2.3]{looijenga}, using the stability range of \cite[Theorem~1.1]{wahl}, in degrees $3* \leq 2g-2$ the cohomology of $\cC_g$ is generated over $H^*(\cM_g)$ by $K$, and the cohomology of $\cC_g^2$ is generated over $H^*(\cM_g)$ by $K_x$, $K_y$, and $\Delta$. Thus, for $g$ large enough
\begin{align}
\begin{split}\label{eqn:beta_nu}
    \beta_\rb &\in H^*(\cM_g)[K,c_1(S),c_2(S)], \\
    \beta_\rt &\in H^*(\cM_g)[K,c_1(S),c_1(\ell)], \\
    \beta_\rd &\in H^*(\cM_g)[K_x,K_y,\Delta,c_1(S),c_1(\ell)].
\end{split}
\end{align}
Every coefficient of $\beta_\nu$ in $H^*(\cM_g)$ has degree at most $j-2$, hence lies in $RH^*(\cM_g)$ by induction. We shall compute the pushed forward classes $f_{\nu!}(\beta_\nu)$ by decomposing each $f_\nu$ as follows:
\begin{align}
\begin{split}\label{eqn:decomposition-f_nu}
    f_\rb &\colon \Yb \overset{i_\rb}{\hookrightarrow} \cC_g \times_{\cM_g} \cG \overset{\pr_2}{\lra} \cG, \\
    f_\rt &\colon \Yt \overset{i_\rt}{\hookrightarrow} \cC_g \times_{\cM_g} \bP_\cG(S) \overset{h_1}{\lra} \cC_g \times_{\cM_g} \cG \overset{\pr_2}{\lra} \cG, \\
    f_\rd &\colon \Yd \overset{i_\rd}{\hookrightarrow} \cC_g^2 \times_{\cM_g} \bP_\cG(S) \overset{h_2}{\lra} \cC_g^2 \times_{\cM_g} \cG \overset{\pr_2}{\lra} \cG.
\end{split}
\end{align}
The maps $i_\nu$ are inclusions which we describe below, and $h_s$ is induced by the projection onto the base $\cG$ of the Grassmann bundle $\bP_\cG(S)$. To prepare for the computation of $f_{\nu!}(\beta_\nu)$, we first describe the $\cY_\nu$ as the zero loci of sections of vector bundles and use these descriptions to compute $i_{\nu!}(1)$.

\smallskip
\noindent\textit{Incidence stacks as vanishing loci.}
The inclusion $i_\rb$ presents the stack $\Yb$ as the closed substack of $\cC_g \times_{\cM_g} \cG$ given by the vanishing locus of the canonical evaluation section of the rank $2$ vector bundle $\Hom(S, \omega_\pi^{\otimes m})$. Indeed, at the level of points, this section sends $(C,x,V)$, with $x \in C$ and $V \in \Grass(2,H^0(C,\omega_C^{\otimes m}))$, to the evaluation map at $x$, $V \to \omega_C^{\otimes m}|_x$. A local computation shows that the section is transverse to the zero section of the bundle, hence
\begin{equation}\label{eqn:irb1}
    i_{\rb!}(1) = c_2(\Hom(S, \omega_\pi^{\otimes m})) = c_2(S^\vee \otimes \omega_\pi^{\otimes m}) = c_2(S) - m c_1(S) K + m^2K^2.
\end{equation}
In this formula, and throughout the proof, we shall drop the pullback symbols $(-)^*$ when it is clear where the classes and bundles come from.

Similarly, $\Yt$ is the vanishing locus of the canonical evaluation section of $\Hom(\ell,J_{3\Delta})$, where $J_{3\Delta}$ was defined in~\eqref{eqn:J3D-E3D}. This vector bundle is of rank $3$ and the canonical section is transverse to the zero section, hence
\[
    i_{\rt!}(1) = c_3(\Hom(\ell,J_{3\Delta})) = c_3(\ell^\vee \otimes J_{3\Delta}).
\]
To compute this Chern class, recall from~\eqref{eqn:J3D-E3D} that
\[
    J_{3\Delta} = (\pr_2)_*((\pr_1^*\omega_\pi^{\otimes m})|_{3\Delta}) = (\pr_2)_*((\pr_1^*\omega_\pi^{\otimes m}) \otimes \cO_{3\Delta})
\]
and that there are surjections $\cO_{3\Delta} \twoheadrightarrow \cO_{2\Delta} \twoheadrightarrow \cO_\Delta$. Let $\cI_\Delta$ be the ideal sheaf of $\Delta$, so that
\begin{equation}\label{eqn:kernel-is-conormal}
    \ker(\cO_{i\Delta} \twoheadrightarrow \cO_{(i-1)\Delta}) = \cI_\Delta^{i-1}/\cI_\Delta^i = (\cI_\Delta/\cI_\Delta^2)^{\otimes i-1} = \omega_\pi^{\otimes i-1}, \quad i = 2,3
\end{equation}
where we have observed that the conormal sheaf of the diagonal $\Delta \subset \cC_g^2$ is canonically identified with the vertical cotangent sheaf $\omega_\pi$. Tensoring with the locally free sheaf $\pr_1^*\omega_\pi^{\otimes m}$ is exact, and since $\pr_2 \colon i\Delta \to \cC_g$ is finite, pushing forward the sequence along $\pr_2$ preserves exactness. We thus obtain short exact sequences
\[
    0 \lra \omega_\pi^{\otimes m+i-1} \lra J_{i\Delta} \lra J_{(i-1)\Delta} \lra 0, \quad i=2,3.
\]
It follows that
\begin{equation}\label{eqn:irt1}
    i_{\rt!}(1) = c_3(\ell^\vee \otimes J_{3\Delta}) = (-c_1(\ell)+mK)(-c_1(\ell)+(m+1)K)(-c_1(\ell)+(m+2)K).
\end{equation}

In an analogous way, $\Yd$ is the vanishing locus of the evaluation section of $\Hom(\ell, J_{2\Delta_x+2\Delta_y})$, where $J_{2\Delta_x+2\Delta_y}$ was defined in~\eqref{eqn:J2Dx2Dy-E2Dx2Dy}. Again, by transversality, and because this is a vector bundle of rank $4$, we obtain
\[
    i_{\rd!}(1) = c_4(\Hom(\ell, J_{2\Delta_x+2\Delta_y})) = c_4(\ell^\vee \otimes J_{2\Delta_x+2\Delta_y}).
\]
To compute this Chern class, we shall use the same strategy as above and exploit the tower
\[
    J_{2\Delta_x+2\Delta_y} \lthra J_{2\Delta_x+\Delta_y} \lthra J_{2\Delta_x} \lthra J_{\Delta_x}.
\]
Recall that $r_x,r_y \colon \cC_g^2 \to \cC_g$ are the projections retaining the first and second marked points respectively, and $s_x,s_y \colon \cC_g^2 \to \cC_g \times_{\cM_g} \cC_g^2$ are the sections doubling those points, respectively. As computed in~\eqref{eqn:kernel-is-conormal} above,
\[
    \ker(\cO_{2\Delta_x} \twoheadrightarrow \cO_{\Delta_x}) \cong r_x^*\omega_\pi, \qquad \text{hence } \ker(J_{2\Delta_x} \twoheadrightarrow J_{\Delta_x}) \cong r_x^*\omega_\pi^{\otimes m+1}.
\]
For an effective Cartier divisor $Z \subset \cC_g \times_{\cM_g} \cC_g^2$, we have
\[
    \ker(\cO_{Z+\Delta_y} \to \cO_Z) \cong \coker(\cO(-Z-\Delta_y) \to \cO(-Z)) \cong \cO(-Z)|_{\Delta_y} \cong (s_y)_* (s_y)^* \cO(-Z).
\]
As before, tensoring with $\pr_1^*\omega_\pi^{\otimes m}$ is exact, and since $\pr_2 \colon a\Delta_x+b\Delta_y \to \cC_g^2$ is finite ($a,b\geq 0$), pushing forward along $\pr_2$ preserves exactness. It follows that we have short exact sequences
\[
\begin{array}{c@{\;}c@{\;}c@{\;}c@{\;}c@{\;}c@{\;}c@{\;}c@{\;}c}
    0 &\lra& r_x^*\omega_\pi^{\otimes m+1} &\lra& J_{2\Delta_x} &\lra& J_{\Delta_x} &\lra& 0, \\[3pt]
    0 &\lra& (r_y^*\omega_\pi^{\otimes m})(-2\Delta) &\lra& J_{2\Delta_x + \Delta_y} &\lra& J_{2\Delta_x} &\lra& 0, \\[3pt]
    0 &\lra& (r_y^*\omega_\pi^{\otimes m+1})(-2\Delta) &\lra& J_{2\Delta_x + 2\Delta_y} &\lra& J_{2\Delta_x + \Delta_y} &\lra& 0.
\end{array}
\]
For example, the kernel in the second sequence is
\[
    (\pr_2)_*(s_y)_* (s_y)^*(\pr_1^*\omega_\pi^{\otimes m} \otimes \cO(-2\Delta_x)) \cong (s_y)^*(\pr_1^*\omega_\pi^{\otimes m} \otimes \cO(-2\Delta_x)) \cong r_y^*\omega_\pi^{\otimes m} \otimes (s_y)^*\cO(-2\Delta_x),
\]
since $\pr_2 \circ s_y = \mathrm{id}$, and $(s_y)^*\cO(-2\Delta_x) \cong \cO(-2\Delta)$. Therefore
\begin{align}
\begin{split}\label{eqn:ird1}
    i_{\rd!}(1) &= c_4(\ell^\vee \otimes J_{2\Delta_x+2\Delta_y}) \\
    &= (-c_1(\ell)+mK_x)(-c_1(\ell)+(m+1)K_x)(-c_1(\ell)+mK_y-2\Delta)(-c_1(\ell)+(m+1)K_y -2\Delta). 
\end{split}   
\end{align}

\smallskip
\noindent\textit{Pushing forward to $\cG$.}
We now come back to the computation of $f_{\nu!}(\beta_\nu)$.
From~\eqref{eqn:beta_nu} we know that $\beta_\rb \in H^*(\cM_g)[K,c_1(S),c_2(S)]$. As the classes $K$, $c_1(S)$, and $c_2(S)$ are defined on $\cC_g \times_{\cM_g} \cG$, the polynomial formula representing $\beta_\rb$ defines a class $\widehat{\beta}_\rb \in H^*(\cC_g \times_{\cM_g} \cG)$. In particular, $\beta_\rb = i_\rb^*(\widehat{\beta}_\rb)$. Likewise, the polynomial formulas for $\beta_\rt$ and $\beta_\rd$ (with coefficients in $H^*(\cM_g)$ and variables $K$, $c_1(S)$, $c_1(\ell)$, $K_x$, $K_y$, $\Delta$) define classes $\widehat{\beta}_\rt \in H^*(\cC_g \times_{\cM_g} \bP_\cG(S))$ and $\widehat{\beta}_\rd \in H^*(\cC_g^2 \times_{\cM_g} \bP_\cG(S))$. Using the factorisation~\eqref{eqn:decomposition-f_nu} and the projection formula, we have
\[
    f_{\rb!}(\beta_\rb) = \pr_{2!}(\widehat{\beta}_\rb i_{\rb!}(1)), \quad f_{\rt!}(\beta_\rt) = \pr_{2!}h_{1!}(\widehat{\beta}_\rt i_{\rt!}(1)), \quad f_{\rd!}(\beta_\rd) = \pr_{2!}h_{2!}(\widehat{\beta}_\rd i_{\rd!}(1)).
\]
The classes $i_{\nu!}(1)$, $\nu \in \{\rb,\rt,\rd\}$, were computed in~\eqref{eqn:irb1}, \eqref{eqn:irt1}, and \eqref{eqn:ird1}. They are polynomials in $K$, $c_1(S)$, $c_2(S)$, $c_1(\ell)$, $K_x$, $K_y$, $\Delta$. The projective bundle formula relation
\[
    c_1(\ell)^2 - c_1(S)c_1(\ell) + c_2(S) = 0 \in H^*(\bP_\cG(S))
\]
can be used to cancel squares or higher powers of $c_1(\ell)$ in the polynomial expressions, up to introducing terms with $c_2(S)$. In other words, both $\widehat{\beta}_\rt i_{\rt!}(1)$ and $\widehat{\beta}_\rd i_{\rd!}(1)$ can be rewritten as $P + c_1(\ell)Q$ with $P$, $Q$ pulled back from $\cC_g^s \times_{\cM_g} \cG$, $s = 1,2$. As $\ell = \cO_{\bP_\cG(S)}(-1)$, we compute
\[
    h_{s!}(1) = 0, \quad h_{s!}(c_1(\ell)) = -1, \quad \text{for } s=1,2.
\]
Hence $h_{s!}(P + c_1(\ell)Q) = -Q$. We have thus so far shown that
\begin{align*}
    \widehat{\beta}_\rb i_{\rb!}(1) &\in RH^*(\cM_g)[K,c_1(S),c_2(S)], \\
    h_{1!}(\widehat{\beta}_\rt i_{\rt!}(1)) &\in RH^*(\cM_g)[K,c_1(S),c_2(S)], \\
    h_{2!}(\widehat{\beta}_\rd i_{\rd!}(1)) &\in RH^*(\cM_g)[K_x,K_y,\Delta,c_1(S),c_2(S)].
\end{align*}
From the Cartesian square
\[
\begin{tikzcd}
\cC_g^s \times_{\cM_g} \cG \arrow[d, "\pr_1"'] \arrow[r, "\pr_2"] & \cG \arrow[d, "p"] \\
\cC_g^s \arrow[r, "\pi_s"']  & \cM_g 
\end{tikzcd}    
\]
with $s = 1,2$ and $\pi_1 = \pi$, base change and the projection formula yield
\[
    \pr_{2!}(\pr_1^*\gamma \cdot \pr_2^*\zeta) = p^*\pi_{s!}(\gamma) \cdot \zeta, \quad \forall \gamma \in H^*(\cC_g^s), \ \zeta \in H^*(\cG).
\]
The class $K$ is pulled back from $\cC_g$, the classes $K_x$, $K_y$ and $\Delta$ are pulled back from $\cC_g^2$, and the classes $c_1(S)$, $c_2(S)$ are pulled back from $\cG$. Hence
\[
    \pr_{2!}(K^a c_1(S)^b c_2(S)^c) = \kappa_{a-1}c_1(S)^b c_2(S)^c, \quad \forall a,b,c \geq 0.
\]
For $s = 2$, we need to compute $\pi_{2!}(K_x^a K_y^b \Delta^c)$ for $a,b,c \geq 0$. As the projections $r_x,r_y \colon \cC_g^2 \to \cC_g$ satisfy $\pi_2 = \pi \circ r_x = \pi \circ r_y$, we have $r_{x!}r_y^* = \pi^* \pi_!$ by the base change formula. Hence
\[
    \pi_{2!}(K_x^a K_y^b) = \pi_! r_{x!}(r_x^*K^a \cdot r_y^*K^b) = \pi_!(K^a \cdot \pi^*\pi_!K^b) = \pi_!(K^a)\pi_!(K^b) = \kappa_{a-1} \kappa_{b-1}.
\]
When a term $\Delta^c$ appears, we use the diagonal map $\delta \colon \cC_g \hookrightarrow \cC_g^2$ and the facts that $\delta_!(1) = \Delta$, $\delta^*\Delta = -K$, and $\pi_2 \circ \delta = \pi$. Then for $c \geq 1$ the projection formula gives
\[
    \pi_{2!}(K_x^a K_y^b \Delta^c) = \pi_{2!} \delta_! \delta^* (K_x^a K_y^b \Delta^{c-1}) = \pi_!(K^{a+b}\cdot(-K)^{c-1}) = (-1)^{c-1} \kappa_{a+b+c-2}.
\]
To summarise our computations thus far, we have shown that
\[
    p^*(\alpha) = \sum_\nu f_{\nu!}(\beta_\nu) \in RH^*(\cM_g)[c_1(S),c_2(S)].
\]

\smallskip
\noindent\textit{Pushing forward to $\cM_g$.}
Set $r = \rank E$. The map $p \colon \cG = \Grass_{\cM_g}(2, E) \to \cM_g$ is a Grassmann bundle whose fibre has dimension $d = 2(r-2)$. Because $p_!((-c_1(S))^d) \in \bQ = H^0(\cM_g)$ is the degree of the Grassmannian $\Grass(2,r)$ in its Plücker embedding, it is non-zero. Hence, by the projection formula,
\[
    \alpha = \frac{p_!(c_1(S)^d \cdot p^*(\alpha))}{p_!(c_1(S)^d)},
\]
so we only need to see that $p_!(c_1(S)^a c_2(S)^b) \in RH^*(\cM_g)$ to finish the proof. The Grassmann bundle $\cG$ is the pullback of the universal Grassmann bundle $\overline{p} \colon \Grass(2,\gamma_r) \to BU(r)$ along a classifying map $f \colon \cM_g \to BU(r)$. By naturality of integration along the fibres
\[
    p_!(c_1(S)^a c_2(S)^b) = f^* \overline{p}_!(c_1(\overline{S})^a c_2(\overline{S})^b),
\]
where $\overline{S}$ is the tautological bundle on $\Grass(2,\gamma_r)$. Since $H^*(BU(r)) = \bQ[c_1,\dots,c_r]$, the right-hand side is a polynomial in the Chern classes $c_i(E)$. It remains to see that they lie in $RH^*(\cM_g)$. But $E = \pi_*(\omega_\pi^{\otimes m})$, and $R^1\pi_*(\omega_\pi^{\otimes m}) = 0$ (by cohomology and base change, the fibre being $H^1(C, \omega_C^{\otimes m}) \cong H^0(C, \omega_C^{\otimes 1-m})^\vee = 0$) allows us to use the Grothendieck--Riemann--Roch formula to obtain
\[
    \mathrm{ch}(E) = \pi_!\left(\mathrm{ch}(\omega_\pi^{\otimes m}) \cdot \mathrm{Td}(\omega_\pi^\vee)\right) = \pi_!\left(e^{mK} \frac{K}{e^K-1} \right).
\]
The component $\mathrm{ch}_a(E)$ is the coefficient of $K^{a+1}$ in the power series above multiplied by $\kappa_a$. Hence all Chern classes of $E$ belong to the tautological ring $RH^*(\cM_g)$. This finishes the induction.
\end{proof}

\begin{proof}[{Proof of the \hyperlink{mumford}{Mumford conjecture}}]
Fix $k \geq 0$ and $g \geq 2$ such that $2g \geq 3k+2$. Let $h > g$ be large enough so that $h > 3k$. By Miller's algebraic independence \cite[Theorem~1.1]{miller}, the map
\[
    \bQ[\kappa_1,\kappa_2,\kappa_3,\dots] \lra H^*(\cM_h)
\]
is injective in degrees $* < h/3$. Combined with \cref{generation}, this gives an isomorphism through degree $k$ in genus $h$. Consider the two maps
\[
    B\Gamma_g \overset{\mathrm{cap}}{\longleftarrow} B\Gamma_{g,1} \overset{\mathrm{stab}}{\lra} B\Gamma_h
\]
given by capping with a disc and by attaching a surface of genus $(h-g)$ with one boundary circle. By Harer stability \cite[Theorems~1.1 \& 1.2]{wahl} both induce isomorphisms in homology through degree $k$, and the kappa classes are compatible with these maps. The theorem follows in genus $g$.
\end{proof}

\section{Simple pencils and disc covers}\label{section:hurwitz}

In this section, we explain how to deduce the vanishing result stated in \cref{open-restriction-vanishing} by comparing $\cU$ to a Hurwitz space whose group completion has very little non-trivial rational homology.

\subsection{Hurwitz spaces}

Let $T \subset \fS_e$ be the set of transpositions in the symmetric group on $e$ elements. For $a \geq 0$, consider the Hurwitz space $\Hur^T_{\fS_e,a}$ parameterising (possibly disconnected) degree $e$ covers of an oriented disc, simply branched at $a$ unordered interior points, with sheets numbered over a fixed boundary basepoint, see e.g. \cite[Definition~4.1]{randal-williams-bourbaki}. The braid group $\beta_a$ acts on $T^a$ and there is a homotopy equivalence
\[
    \Hur^T_{\fS_e,a} \simeq T^a \sslash \beta_a,
\]
so we shall also think of a path component of $\Hur^T_{\fS_e,a}$ as a tuple $[s_1,\dots,s_a]$, $s_i \in T$, modulo the equivalence relation
\[
    [s_1,\dots,s_a] = [s_1,\dots,s_{i-1},s_is_{i+1}s_i^{-1},s_i,s_{i+2},\dots,s_a].
\]
Juxtaposition of discs gives a monoid structure on
\[
    \Hur^T_{\fS_e} = \bigsqcup_{a \geq 0} \Hur^T_{\fS_e,a}.
\]
Choose an ordering $T = \{t_1,\dots,t_q\}$ of the transpositions, and let
\[
    v = [t_1,t_1,t_2,t_2,\dots,t_q,t_q] \in H_0(\Hur^T_{\fS_e}).
\]
\begin{lemma}\label[lemma]{hurwitz-vanishing}
For $j \geq 2$ and $z \in H_j(\Hur^T_{\fS_e})$, there exists $N \geq 0$ such that $z \cdot v^N = 0$.
\end{lemma}
\begin{proof}
Let $t \in T$ be a transposition. The total monodromy $t^2 = 1$ of $(t,t)$ is trivial, hence \cite[Lemma~5.1]{randal-williams-bourbaki} shows that $[t]^2 \in H_0(\Hur^T_{\fS_e})$ is a central element of the homology algebra. Inverting $v = \prod_{t \in T} [t]^2$ makes every factor invertible, hence inverts every $[t]$. As these generate the monoid of components of $\Hur^T_{\fS_e}$, the group completion theorem \cite[\S~5.1]{randal-williams-bourbaki} shows that
\[
    H_*(\Hur^T_{\fS_e})[v^{-1}] \cong H_*(\Omega B \Hur^T_{\fS_e}).
\]
By \cite[Corollary~5.4]{randal-williams-bourbaki}\footnote{The proof given in that reference contains a small oversight, as pointed out in \cite[Remark~4.5.2]{landesman-levy-2024}. However, in the suggested correction of loc. cit., the proof of Proposition~4.5.1 uses Lemma~4.4.2 which only applies to generating tuples. Indeed, although the rack $T$ is connected, a word containing only the commuting transpositions $(12)$ and $(34)$ does not generate the rack. It follows that words of the form $(12)^i(34)^{a-i}$ give different connected components of $\Hur^T_{\fS_e,a}$, hence the $\pi_0$ of that space does not stabilise. (Compare \cite[p.~732]{ellenberg-venkatesh-westerland}.) A correct proof appears as \cite[Theorem~6.0.6 \& Lemma~6.0.1]{landesman-levy-2025}.}, each path component of $\Omega B \Hur^T_{\fS_e}$ has the rational cohomology of the circle $S^1$. Hence
\[
    H_*(\Hur^T_{\fS_e})[v^{-1}] = 0
\]
in degrees $* \geq 2$. This proves the lemma as $z \in H_{*\geq 2}(\Hur^T_{\fS_e})$ maps to zero in the localisation at the central element $v$ precisely when it is annihilated by a power of $v$.
\end{proof}

\subsection{Disc covers}

We shall now relate components of the Hurwitz space $\Hur^T_{\fS_e}$ to the moduli spaces of surfaces with boundary using branched covers. For $a \geq 0$, let
\[
    \Hur^T_{\fS_e,a}(12) \subset \Hur^T_{\fS_e,a}
\]
be the union of those components whose tuples $(s_1,\dots,s_a)$ have product $s_1\cdots s_a = (12)$ and generate a transitive subgroup $\langle s_1,\dots,s_a \rangle$ of $\fS_e$. Assume that $\Hur^T_{\fS_e,a}(12)$ is non-empty. For a cover $X \to \bD$ in this locus, transitivity ensures that $X$ is connected. The space $X$ is then a surface with $e-1$ boundary circles, Euler characteristic $e-a$, and genus $\frac{1}{2}(a-2e+3)$ by the Riemann--Hurwitz formula. Forgetting the covering map gives a classifying map
\[
    F_a \colon \Hur^T_{\fS_e,a}(12) \lra B\Gamma_{\frac{1}{2}(a-2e+3),e-1}, \quad [X \to \bD] \longmapsto [X].
\]
\begin{proposition}\label[proposition]{forget-vanishing}
Let $j \geq 2$ and assume that $3j \leq a-2e+1$. Then the induced morphism
\[
    (F_a)_* \colon H_j(\Hur^T_{\fS_e,a}(12)) \lra H_j(B\Gamma_{\frac{1}{2}(a-2e+3),e-1})
\]
is zero.
\end{proposition}
\begin{proof}
Appending the word $v = (t_1,t_1,\dots,t_q,t_q)$ induces a map
\[
    r_v \colon \Hur^T_{\fS_e,a}(12) \lra \Hur^T_{\fS_e,a+2q}(12).
\]
Its effect on the source of the branched cover is gluing a surface $W$ with $e-1$ incoming and $e-1$ outgoing boundary circles, which increases the genus by $q$. To see this, it is easier to append one word $(t,t)$ at a time. Let $t = (mn)$. Then the branched cover of the disc corresponding to $[t,t]$ is diffeomorphic to the disjoint union of an annulus with one boundary labelled by $m$ and the other by $n$, and $e-2$ discs with boundaries labelled by elements of $\{1,\dots,e\} \setminus \{m,n\}$. For an element $[X \to \bD] \in \Hur^T_{\fS_e,a}(12)$, $X$ is a surface with boundary components labelled by $(12), 3, \dots, e$. Appending $[t,t]$ corresponds to gluing together intervals on the boundaries of $X$ and the annulus. The intervals are matched using their labels. If $(mn) = (12)$, we glue two intervals on the boundaries of the annulus to two intervals on the boundary labelled $(12)$ on $X$ (and the remaining $e-2$ discs to the other boundaries). The result is gluing in a $2$-holed torus on the boundary of $X$ labelled by $(12)$, which increases the genus by~$1$. If $m,n \notin \{1,2\}$, we glue the two intervals on the boundary of the annulus to two intervals on the boundaries labelled by $m$ and $n$ of $X$. The result is gluing in a $4$-holed sphere on the boundaries of $X$ labelled by $m$ and $n$, increasing the genus by~$1$ as $X$ is connected. In the last case, a similar argument shows that we also glue a $4$-holed sphere on the boundaries of $X$ labelled by $(12)$ and $n$ or $m$, which also increases the genus by~$1$. We thus obtain a homotopy commutative diagram:
\[
\begin{tikzcd}
    \Hur^T_{\fS_e,a}(12) \arrow[r, "F_a"] \arrow[d, "r_v"'] & B\Gamma_{\frac{1}{2}(a-2e+3),e-1} \arrow[d, "- \cup_\partial W"]\\
    \Hur^T_{\fS_e,a+2q}(12) \arrow[r, "F_{a+2q}"'] & B\Gamma_{\frac{1}{2}(a-2e+3)+q,e-1}
\end{tikzcd}
\]
Let $z \in H_j(\Hur^T_{\fS_e,a}(12))$. By \cref{hurwitz-vanishing}, there exists $N \geq 0$ such that
\[
    z \cdot v^N = (r_v^{\circ N})_*(z) = 0 \in H_j(\Hur^T_{\fS_e,a+2Nq}(12)) \subset H_j(\Hur^T_{\fS_e}).
\]
Combining this with the commutative square above, we see that $(F_a)_*(z)$ is in the kernel of the gluing morphism
\[
    (- \cup_\partial W \cup_\partial \dots \cup_\partial W)_* \colon H_j(B\Gamma_{\frac{1}{2}(a-2e+3),e-1}) \lra H_j(B\Gamma_{\frac{1}{2}(a-2e+3)+Nq,e-1}).
\]
By Harer stability \cite[Theorem~1.1]{wahl}, this morphism is an isomorphism when $a-2e+1 \geq 3j$. It follows that $(F_a)_*(z) = 0$.
\end{proof}

\begin{repeatproposition}{open-restriction-vanishing}
Let $j \geq 2$ and assume that $3j \leq 2g-2$. Then the induced morphism
\[
    (p|_\cU)^* \colon H^j(\cM_g) \lra H^j(\cU)
\]
is zero.
\end{repeatproposition}
\begin{proof}
We shall first compare $\cU$ to a Hurwitz space. A pencil $(C,V)$ of $\cU$ yields a simply branched cover $f_V \colon C \to \bP(V^\vee) \cong \bP^1$ of degree $e$. However, the isomorphism $\bP(V^\vee) \cong \bP^1$ is not canonical, and there is no preferred ordering of the $e$ points in a generic fibre. We rigidify this situation to obtain a map to a Hurwitz space\footnote{A similar construction appears in \cite[\S \S~3.1,~4.2]{das-petersen}.}. Let $S$ be the tautological rank two bundle on $\cU$ and
\[
    \cB = \set{(C,V,q)}{q \text{ is a branch point of } f_V} \subset \bP_\cU(S^\vee)
\]
be the universal branch divisor, which is finite étale over $\cU$ of degree $b = 2e+2g-2$. Let $\widetilde{\cU} \subset \cB^{\times_\cU 3}$ be the complement of the fat diagonal, parameterising the choice and ordering of $3$ distinct branch points. Then $\widetilde{\cU} \to \cU$ is a finite cover of degree $b(b-1)(b-2)$, and the pullback of the $\bP^1$-bundle $\bP_\cU(S^\vee)$ is canonically trivialised over $\widetilde{\cU}$ by the cross-ratio sending the ordered branch points to $0,1,\infty$. Let $f \colon \cC \to \bP^1 \times \widetilde{\cU}$ be the universal branched cover. Then the divisor $f^*(\infty) = 2z + D$, where $z$ is the unique ramification section $z \colon \widetilde{\cU} \to \cC$ and $D \to \widetilde{\cU}$ is finite étale of degree $e-2$. Because $f$ has ramification index $2$ along $z$, the degree $2$ part of its jet gives an isomorphism 
\[
    \mathrm{d}_z^2f \colon z^*T_{\cC / \widetilde{\cU}}^{\otimes 2} \overset{\sim}{\to} T_\infty\bP^1 \otimes_\bC \cO_{\widetilde{\cU}}.
\]
Let $\xi \in T_\infty\bP^1$ be a fixed non-zero vector. The vector $\xi$ has two lifts $v$ and $-v$ satisfying $\mathrm{d}_z^2f((\pm v)^{\otimes 2}) = \xi$, which can be used to label the branches at $z$. Formally, let
\[
    \widehat{\cU} = \set{v \in z^*T_{\cC / \widetilde{\cU}}}{\mathrm{d}_z^2f(v^{\otimes 2}) = \xi} \times_{\widetilde{\cU}} \mathrm{Isom}_{\widetilde{\cU}}(\{3,\dots,e\} \times \widetilde{\cU}, D).
\]
This is a $\bZ/2 \times \fS_{e-2}$-torsor over $\widetilde{\cU}$. Label $v$ by $1$ and $-v$ by $2$, and label the remaining lifts by the chosen ordering of $D$. Starting from the universal branched cover $\cC \to \bP^1 \times \widehat{\cU}$, taking the real oriented blow-up of $\cC$ at $z \cup D$ and of $\bP^1 \times \widehat{\cU}$ at $\infty$ produces a family of branched covers of the disc with boundary basepoint $[\xi]$ and an ordering of the sheets above it. By our conventions, the boundary monodromy is $(12)$. Hence we have obtained a continuous map
\[
    \Phi \colon \widehat{\cU} \lra \Hur^T_{\fS_e,2g+2e-3}(12).
\]
Because the preimage of a small disc around $\infty$ is the disjoint union of $e-1$ discs, the map 
\[
    \widehat{\cU} \overset{q}{\lra} \cU \overset{p|_\cU}{\lra} \cM_g
\]
factors up to homotopy as
\[
    \widehat{\cU} \overset{\Phi}{\lra} \Hur^T_{\fS_e,2g+2e-3}(12) \overset{F_{2g+2e-3}}{\lra} B\Gamma_{g,e-1} \overset{\mathrm{cap}}{\lra} B\Gamma_g \simeq \cM_g
\]
where $\mathrm{cap}$ is the map gluing in discs to the boundary circles. For $j \geq 2$ and $3j \leq 2g-2$, \cref{forget-vanishing} gives $F_{2g+2e-3}^* = 0$ in degree $j$. Hence $q^* (p|_\cU)^* = 0$ in degree $j$. Transfer for the finite cover $q$ makes $q^*$ injective, hence $(p|_\cU)^* = 0$ in degree $j$.
\end{proof}

\section{Algebraic independence}

The proofs of the algebraic independence of the classes $\kappa_i$ in the stable range by Miller and Morita \cite{miller,morita} both use explicit constructions with double covers. However, they also rely on iterating these constructions and thus require some more technical work. We use the present article as an opportunity to explain a shorter, simpler proof.
\begin{theorem}[Miller, Morita]
The morphism
\[
    \bQ[\kappa_1,\kappa_2,\kappa_3,\dots] \lra H^*(\cM_g)
\]
is injective in degrees $* \leq \frac{2}{3}g$.
\end{theorem}
\begin{proof}
We start by recalling the double-cover construction of Atiyah \cite[\S~2]{atiyah} used by Miller \cite[\S~3]{miller} and Morita \cite[\S~4]{morita}. More precisely, we use the case $m=2$ of Morita's $m$-construction. Given a pointed curve $(C,x)$ of genus $g \geq 2$, choose a connected étale double cover $p \colon C_1 \to C$, followed by a double cover $f \colon \widetilde{C} \to C_1$ branched at the two points of $p^{-1}(x)$. The composite $p \circ f$ has degree $4$ and ramification profile $(2,2)$ over $x$. By Riemann--Hurwitz, $\widetilde{C}$ is a curve of genus $4g-2$. Furthermore, by \stacks{0BWJ}, we have
\begin{equation}\label{eqn:pullback-canonical}
    K_{\widetilde{C}} = (p \circ f)^*\left(K_C + \frac{1}{2}[x] \right).
\end{equation}
We implement this construction in families\footnote{Here, our use of stacks allows us to bypass Morita's arguments in \cite[Propositions~4.3 \&~4.4]{morita}. Indeed, we directly work with a stack of root bundles, rather than passing to covers of schemes to construct the roots.}. Let $\cH_g$ be the stack parameterising such constructions. In other words, on a test scheme $S$, $\cH_g(S)$ is the groupoid of tuples $(C,x,T,\alpha,L,\beta)$ such that
\begin{itemize}
    \item $C \to S$ is a curve of genus $g$,
    \item $x \colon S \to C$ is a section,
    \item $T$ is a line bundle on $C$,
    \item $\alpha \colon T^{\otimes 2} \overset{\sim}{\to} \cO_C$ is an isomorphism,
    \item $L$ is a line bundle on $C_1 = \underline{\Spec}_C(\cO_C \oplus T)$,
    \item $\beta \colon L^{\otimes 2} \overset{\sim}{\to} \cO_{C_1}(p^*D)$ is an isomorphism,
\end{itemize}
where $p \colon C_1 \to C$ is the projection and $D = x(S)$ is the image of the section. Remembering either the pointed curve $(C,x)$ or the source $\widetilde{C}$ of the double cover of $C_1$ branched along $p^*D$ determined by $(L,\beta)$ gives two projections:
\[
    \cM_{g,1} \overset{t}{\longleftarrow} \cH_g \overset{s}{\lra} \cM_{4g-2}.
\]
Given the line bundle $\cO_{C_1}(p^*D)$, there are finitely many isomorphism classes of line bundles $L$ such that $L^{\otimes 2} \cong \cO_{C_1}(p^*D)$. Furthermore, once such an isomorphism $(L,\beta)$ is fixed, its automorphism group is $\mu_2 \cong \bZ/2$. The same reasoning applies to $(T,\alpha)$. It follows that the projection $t$ is a composition of finite covers and $\mu_2$-gerbes. Hence $t^*$ is injective on rational cohomology. We shall use this injectivity to transport hypothetical relations in high genus to relations on $\cM_{g,1}$. 

First, we compute how tautological classes on $\cM_{g,1}$ and $\cM_{4g-2}$ are related when pulled back to $\cH_g$. If $F \colon \widetilde{\cC} \to \cC$ is the universal composite branched cover over $\cH_g$ and $D \subset \cC$ is the image of the universal section, the family version of~\eqref{eqn:pullback-canonical} is
\[
    K_{\widetilde{\cC}} = F^*\left(K_\cC + \frac{1}{2}D\right).
\]
By adjunction $D^2 = - K_\cC \cdot D$, hence
\[
    (K_\cC+D/2)^{i+1} =K_\cC^{i+1}+(1-2^{-i-1})K_\cC^i D.
\]
Since $F$ has degree $4$, pushing forward and using the projection formula gives
\begin{equation}\label{eqn:st-equation}
    s^* \kappa_i = t^*(4\kappa_i + (4-2^{1-i})\psi^i),
\end{equation}
where $\psi$ is the first Chern class of the cotangent bundle at the marked point. (Compare \cite[Proposition~5.4.(ii)]{morita} for the analogous formula.)  

We now show by contradiction that no stable relation can hold. Give $\kappa_i$ weight $i$, and suppose that $P$ is a non-zero stable homogeneous polynomial relation of minimal weight $d$. By injectivity of $t^*$ and~\eqref{eqn:st-equation}, we have
\[
    P\left(4\kappa_1 + 3\psi, 4\kappa_2 + (4-2^{-1})\psi^2, \dots, 4\kappa_d + (4-2^{1-d})\psi^d\right) = 0 \in H^*(\cM_{g,1})
\]
for $g$ large enough. Let $r$ be the smallest index such that $X_r$ appears in $P(X_1,\dots,X_d)$. Then the coefficient of $\psi^r$ is exactly
\begin{equation}\label{eqn:derivative-relation}
        (4-2^{1-r}) \frac{\partial P}{\partial X_r}(4\kappa_1,\dots,4\kappa_d) = 0.
\end{equation}
By \cite[Proposition~2.2]{looijenga} we have that $H^*(\cM_{g,1}) \cong H^*(\cM_g)[\psi]$ for $g$ large enough. So the equation~\eqref{eqn:derivative-relation} holds in $H^*(\cM_g)$. But it is a non-zero polynomial of weight $d-r < d$, which contradicts minimality of $d$. This finishes the proof when $g$ is large enough, and we use the ranges of \cite[Theorems~1.1 \&~1.2]{wahl} for the explicit bounds in the statement.
\end{proof}

\printbibliography

\end{document}